\documentclass[12pt]{article}
\usepackage{amsmath,amssymb,amsthm,comment}

\newtheorem{theorem}{Theorem}[section]
\newtheorem{thmy}{Theorem}

\newtheorem{corollary}[theorem]{Corollary}

\newtheorem{example}[theorem]{Example}

\newcommand{\F}{\mathcal F}

\newcommand{\gen}[1]{\langle #1\rangle}
\DeclareMathOperator{\Fix}{Fix}

\def\barr{\begin{array}}
\def\earr{\end{array}}

\title{On fixed-point subgroups of automorphisms of ZM-groups}
\author{Alexandru-Nicolae Obreja and Marius T\u arn\u auceanu}
\date{December 7, 2026}

\begin{document}

\maketitle

\begin{abstract}
Given a ZM-group $G={\rm ZM}(m,n,r)$, let $\mathcal{F}$ denote the set of fixed-point subgroups of all automorphisms of $G$. We prove that $\mathcal{F}$ never coincides with the subgroup lattice $\mathcal{L}(G)$. Furthermore, we determine the triples $(m,n,r)$ for which $\mathcal{F}$ forms a sublattice or is a dense subset of $\mathcal{L}(G)$.
\end{abstract}

{\small
\noindent
{\bf MSC2020\,:} Primary 20D30; Secondary 20D45, 20F16.

\noindent
{\bf Key words\,:} ZM-group, fixed-point subgroup, subgroup lattice, sublattice, dense subset.}

\section{Introduction}

The starting point for our discussion is the following problem (see \cite[Problem 8.4]{1}):

\bigskip\noindent{\bf Problem 1.} Characterize the finite groups with the property that every subgroup is the fixed-point subgroup of some automorphism.
\bigskip

Note that if a finite group $G$ satisfies this property, then $G$ admits a fixed-point-free automorphism $f$, and hence it is solvable by the main result of \cite{6}. Moreover, if $f$ is of prime order, then $G$ must be nilpotent by Thompson's celebrated theorem \cite{8}.

In \cite{5}, we solved this problem for finite-dimensional vector spaces and finite abelian groups, and generalized it to the following problem.

\bigskip\noindent{\bf Problem 2.} Characterize the finite groups $G$ such that the set $\{{\rm Fix}(f)\mid f\in{\rm Aut}(G)\}$ forms a sublattice or a dense subset of the subgroup lattice $\mathcal{L}(G)$. 
\bigskip

Recall that a nonempty subset $\mathcal{F}$ of a lattice $(\mathcal{L}, \wedge, \vee)$ is called a \textit{sublattice} if it is closed under $\wedge$ and $\vee$, and a \textit{dense subset} if for every $x, y \in \mathcal{L}$ with $x < y$ and $x$ non-maximal in $y$, there exists $z \in \mathcal{F}$ such that $x < z < y$.

In what follows, we investigate these problems for ZM-groups. Let $\mathcal{F}=\{{\rm Fix}(f)\mid f\in{\rm Aut}({\rm ZM}(m,n,r))\}$. Our main results are the following.

\begin{theorem}\label{th:all}
The set $\mathcal{F}$ never coincides with $\mathcal{L}({\rm ZM}(m,n,r))$.
\end{theorem}

More precisely, we will prove that ${\rm ZM}(m,n,r)$ has no fixed-point-free automorphism.

\begin{theorem}\label{th:lattice}
The set $\mathcal{F}$ forms a sublattice of $\mathcal{L}({\rm ZM}(m,n,r))$ if and only if $d^2\mid n$, where $d=o_m(r)$. In this case, $\mathcal{F}$ coincides with the interval $[\gen{b^{n/d}},G]$.
\end{theorem}

Note that if the set $\mathcal{F}$ forms a sublattice of $\mathcal{L}({\rm ZM}(m,n,r))$, then its smallest element is the absolute center
\begin{equation}
L({\rm ZM}(m,n,r))=\langle b^{de}\rangle,\nonumber
\end{equation}where
\begin{equation}
e=\min\{s\in\mathbb{N}^*\mid d^2s\equiv 0\, ({\rm mod}\, n)\}\nonumber
\end{equation}(see \cite[Theorem 2.4]{3}). When $n=d^2$, we have $e=1$ and $L({\rm ZM}(m,n,r))=Z({\rm ZM}(m,n,r))=\langle b^d\rangle$.

\begin{theorem}\label{th:dense}
The set $\mathcal{F}$ is a dense subset of $\mathcal{L}({\rm ZM}(m,n,r))$ if and only if one of the following conditions holds:
\begin{enumerate}
\item[{\rm (1)}] $n$ is a prime (in which case $\mathcal{F}=\mathcal{L}({\rm ZM}(m,n,r))\setminus\{1\}$), or
\item[{\rm (2)}] $m$ is a prime, $n=p^k$ for some prime $p$ and integer $k\geq 2$, and $d=p$ (in which case $\mathcal{F}=\mathcal{L}({\rm ZM}(m,n,r))\setminus\{1, \langle a\rangle\}$).
\end{enumerate}
\end{theorem}

In particular, since for any odd integer $m\geq 3$ the dihedral group $D_{2m}$ of order $2m$ is isomorphic to ${\rm ZM}(m,2,m-1)$ and $n=2$ is prime, Theorem 1.3 yields the following consequence.

\begin{corollary}
For every odd integer $m\geq 3$, the set $\mathcal{F}$ of fixed-point subgroups of automorphisms of the dihedral group $D_{2m}$ is a dense subset of $\mathcal{L}(D_{2m})$ (specifically, $\mathcal{F}=\mathcal{L}(D_{2m})\setminus\{1\}$).
\end{corollary}

The paper is organized as follows. In Section 2, we review the main properties of ZM-groups, focusing on the fixed-point subgroups of their automorphisms. Section 3 is devoted to the proofs of the above theorems.

Most of our notation is standard. For elementary concepts and results in group theory, we refer the reader to \cite{4}.

\section{Fixed-point subgroups of automorphisms of ZM-groups}

A \textit{ZM-group} is a finite group all of whose Sylow subgroups are cyclic. By \cite{4}, such a group is of the form
\begin{equation}
{\rm ZM}(m,n,r)=\langle a, b \mid a^m = b^n = 1,\, b^{-1} a b = a^r\rangle, \nonumber
\end{equation}where the triple $(m,n,r)$ satisfies the conditions
\begin{equation}
{\rm gcd}(m,n)={\rm gcd}(m,r-1)=1 \mbox{ and } r^n\equiv 1\, ({\rm mod} \, m). \nonumber
\end{equation}Note that $|{\rm ZM}(m,n,r)|=mn$, ${\rm ZM}(m,n,r)'=\langle a\rangle$ and $Z({\rm ZM}(m,n,r))=\langle b^d\rangle$, where $d$ is the multiplicative order of $r$ modulo $m$, i.e.
\begin{equation}
d=o_m(r)={\rm min}\{k\in\mathbb{N}^* \mid r^k\equiv 1\, ({\rm mod} \, m)\}.\nonumber
\end{equation}Notice also that $m$ must be odd: if $2\mid m$, then ${\rm gcd}(m,r-1)=1$ forces $r$ to be even, contradicting $r^n\equiv 1\, ({\rm mod} \, m)$.

The subgroups of ${\rm ZM}(m,n,r)$ have been completely described in \cite{2}. Set
\begin{equation}
L=\left\{(m_1,n_1,s)\in\mathbb{N}^3\, \mid\, m_1|m,\, n_1|n,\, s<m_1,\, m_1|s\frac{r^n-1}{r^{n_1}-1}\right\}.\nonumber
\end{equation}Then there is a bijection between $L$ and the subgroup lattice $\mathcal{L}({\rm ZM}(m,n,r))$, namely the function that maps a triple $(m_1,n_1,s)\in L$ to the subgroup $H_{(m_1,n_1,s)}$ defined by
\begin{equation}
H_{(m_1,n_1,s)}=\bigcup_{k=1}^{\frac{n}{n_1}}(b^{n_1}a^s)^k\langle a^{m_1}\rangle=\langle a^{m_1},b^{n_1}a^s\rangle.\nonumber
\end{equation}

The general form of an automorphism of ${\rm ZM}(m,n,r)$ has been determined in \cite[Theorem 2.1]{3}. 

\begin{theorem}\label{th:aut}
Each automorphism of ${\rm ZM}(m,n,r)$ is given by
\begin{equation}
b^ua^v\mapsto b^{yu}a^{x_1v+x_2[u]_r},\, u,v\geq 0,\nonumber
\end{equation}for a unique triple of integers $(x_1,x_2,y)$ such that
\begin{equation}
0\leq x_1,x_2<m,\, (x_1,m)=1,\, 0\leq y<n \mbox{ and } y\equiv 1\, ({\rm mod}\, d),\nonumber
\end{equation}where
\begin{equation}
[u]_r=\left\{\barr{lll}
    \!\!1+r+\cdots+r^{u-1},&u>0\\
    \!\!0,&u=0.\earr\right.\nonumber
\end{equation}In particular, we have
\begin{equation}
|{\rm Aut}({\rm ZM}(m,n,r))|=m\varphi(m)\frac{n}{d}\,.\nonumber
\end{equation}
\end{theorem}

Moreover, the structure of the fixed-point subgroup of such an automorphism follows from \cite[Theorem 2.2]{7}.

\begin{theorem}\label{th:fix}
	Let $f=f_{(x_1,x_2,y)}$ be as in Theorem~\ref{th:aut}. Put
	\[
	g=\gcd(m,x_1-1),\qquad k=\frac{g}{\gcd(g,x_2)},\qquad
	m_1=\frac{m}{g},
	\]
	\[
	n_1=\operatorname{lcm}\left(\frac{n}{\gcd(n,y-1)},o_k(r)\right).
	\]
	Then $\Fix(f)=H_{(m_1,n_1,s)}$, where $s$ is the unique integer $0\le s<m_1$ satisfying
	\[
	(x_1-1)s\equiv-x_2[n_1]_r\pmod m.
	\]
	In particular, $|\Fix(f)|=mn/(m_1n_1)$.
\end{theorem}
Indeed, $b^ua^v$ is fixed precisely when
\begin{equation}\label{eq:fixed}
	(y-1)u\equiv0\pmod n,\qquad
	(x_1-1)v\equiv-x_2[u]_r\pmod m.
\end{equation}
For a given $u$, the second congruence has a solution in $v$ exactly when
$g\mid x_2[u]_r$, or equivalently $k\mid [u]_r$. Since $r-1$ is a unit
modulo $k$ and $(r-1)[u]_r=r^u-1$, this last condition is $o_k(r)\mid u$.
The first congruence requires $n/\gcd(n,y-1)\mid u$. Their least common
multiple is therefore the least positive admissible exponent $n_1$.
At $u=n_1$, dividing the second congruence by $g$ determines $v$ uniquely
modulo $m/g=m_1$, giving the stated value of $s$.

\section{Proofs of the main results}

\begin{proof}[Proof of Theorem 1.1.]
Assume that there exists $f_{(x_1,x_2,y)}\in{\rm Aut}({\rm ZM}(m,n,r))$ such that $Fix(f_{(x_1,x_2,y)})=1$. Under the notation in Theorem 2.2, we obtain
\begin{equation}
(m,x_1-1)=1 \mbox{ and } \left[\frac{n}{(n,y-1)}\,, o_{\frac{(m,x_1-1)}{(m,x_1-1,x_2)}}(r)\right]=n.\nonumber
\end{equation}Since $(m,x_1-1)=1$, we have $\frac{(m,x_1-1)}{(m,x_1-1,x_2)}=1$ and so $o_{\frac{(m,x_1-1)}{(m,x_1-1,x_2)}}(r)=1$. Consequently, the second condition reduces to $\frac{n}{(n,y-1)}=n$, which implies that $(n,y-1)=1$. Since $d$ divides both $n$ and $y-1$, we get $d=1$, that is, $r\equiv 1\, ({\rm mod} \, m)$. This leads to $m={\rm gcd}(m,r-1)=1$, a contradiction.
\end{proof}

\begin{proof}[Proof of Theorem 1.2]
	Suppose first that $\F$ is a sublattice. Since $\F$ is finite and
	closed under intersections, the intersection of all its members belongs
	to $\F$. This intersection is the absolute center, so by
	\cite[Theorem 2.4]{3} there exists an automorphism $f$ with
	\[
	\Fix(f)=L(G)=\gen{b^{de}},\qquad
	e=\frac{\operatorname{lcm}(d^2,n)}{d^2}.
	\]
	In particular $\Fix(f)\cap\gen a=1$. As in the proof of
	Theorem~\ref{th:all}, this implies $\gcd(m,x_1-1)=1$ and hence
	$|\Fix(f)|=\gcd(n,y-1)$. On the other hand,
	$de=n/\gcd(d,n/d)$ divides $n$, so $\gen{b^{de}}$ has order $n/(de)$.
	Comparing these orders gives $de=n/\gcd(n,y-1)$. Since $d\mid\gcd(n,y-1)$,
	we have $de\mid n/d$. Multiplication by $d$ yields
	$\operatorname{lcm}(d^2,n)=d^2e\mid n$, as required.
	
	Conversely, suppose $d^2\mid n$. Then $d\mid n/d$, so
	$r^{n/d}\equiv1\pmod m$. Since $r-1$ is invertible modulo $m$,
	we obtain $[n/d]_r\equiv0\pmod m$. Moreover $n\mid(y-1)n/d$.
	By \eqref{eq:fixed}, every automorphism fixes $b^{n/d}$. Hence
	$\F\subseteq[\gen{b^{n/d}},G]$.
	
	For the reverse inclusion, we establish a construction that will also apply
	in the proof of Theorem~\ref{th:dense}. Take any admissible
	$H_{(m_1,n_1,s)}$ with $n_1\mid n/d$. We choose $x_1$ to prescribe the
	fixed subgroup inside $\gen a$, and $y$ to prescribe the possible
	$b$-exponents of fixed elements.
	
	Choose $x_1$ with $\gcd(x_1,m)=1$ and $\gcd(m,x_1-1)=m/m_1$.
	For each prime power $\ell^a\parallel m$, this can be done locally by
	taking $x_1\equiv1+\ell^{v_\ell(m/m_1)}\pmod{\ell^a}$. The chosen
	residue is a unit even when the exponent is zero, since $m$ is odd.
	The Chinese remainder theorem combines these residues. It follows that
	$a^v$ is fixed exactly when $m_1\mid v$. Next, take
	$y\equiv1+n/n_1\pmod n$. This is an admissible choice because
	$n_1\mid n/d$ gives $d\mid n/n_1$. With this $y$, the first congruence
	in \eqref{eq:fixed} is equivalent to $n_1\mid u$.
	
	It remains to make $b^{n_1}a^s$ fixed. Put $c=\gcd(m_1,r^{n_1}-1)$.
	The subgroup condition says that $m_1$ divides
	$s(1+r^{n_1}+\cdots+r^{(n/n_1-1)n_1})$. Modulo $c$ each term in the sum
	is $1$, so $c\mid s(n/n_1)$. Since $c\mid m$ and $\gcd(m,n)=1$,
	we obtain $c\mid s$. This is precisely the condition for the first of
	the following congruences to have an integer solution $w$. Choose such
	a $w$ and use the second congruence to define $x_2$:
	\[
	(1-r^{n_1})w\equiv s\pmod{m_1},\qquad
	x_2\equiv(x_1-1)(r-1)w\pmod m .
	\]
	Then $(r-1)[n_1]_r=r^{n_1}-1$ gives
	\[
	(x_1-1)s+x_2[n_1]_r
	\equiv (x_1-1)\bigl(s+(r^{n_1}-1)w\bigr)
	\equiv0\pmod m.
	\]
	Indeed, $m_1$ divides the bracket and $m/m_1$ divides $x_1-1$.
	Thus both generators are fixed, giving $H_{(m_1,n_1,s)}\le\Fix(f)$.
	
	To prove equality, let $b^ua^v$ be fixed and write $u=jn_1$, as the
	choice of $y$ permits. In $G/\gen a$, the elements $b^ua^v$ and
	$(b^{n_1}a^s)^j$ have the same image. Both are fixed, so
	$(b^{n_1}a^s)^{-j}b^ua^v$ is a fixed element of $\gen a$ and therefore
	belongs to $\gen{a^{m_1}}$. Multiplying back by $(b^{n_1}a^s)^j$ shows
	that $b^ua^v\in H_{(m_1,n_1,s)}$.
	
	Finally, if $H_{(m_1,n_1,s)}$ contains $b^{n/d}$, its image in
	$G/\gen a$ contains $b^{n/d}\gen a$. This image is generated by
	$b^{n_1}\gen a$, so $n_1\mid n/d$. The construction just given applies,
	and $\F=[\gen{b^{n/d}},G]$, a sublattice of $\mathcal{L}(G)$.
\end{proof}

\begin{proof}[Proof of Theorem 1.3]
	Suppose $\F$ is dense. As in the proof of Theorem~\ref{th:lattice},
	every member of $\F$ contained in $\gen b$ has order divisible by $d$.
	If $d$ were composite, the cyclic subgroup $\gen{b^{n/d}}$ of order
	$d$ would have a nontrivial proper subgroup. The nonempty open interval
	$(1,\gen{b^{n/d}})$ would then contain no member of $\F$. Thus $d=p$
	is prime. Every prime dividing $n$ divides $d$, so $n=p^k$.
	If $k\ge2$, Theorem~\ref{th:lattice} gives
	$\F=[\gen{b^{n/d}},G]$. If $m$ were composite, the interval
	$(1,\gen a)$ would be nonempty and disjoint from $\F$, since
	$\gcd(m,p)=1$. Hence $m$ is prime in this case.
	
	Conversely, suppose $n=p$ is prime. Then $d=p$, since $1<d\mid n$.
	The quotient $G/\gen a$ has order $p$, so the image of a subgroup is
	either the whole quotient or trivial. In the first case, the image of
	$H_{(m_1,n_1,s)}$ is generated by $b^{n_1}\gen a$, which forces $n_1=1$.
	The construction in the proof of Theorem~\ref{th:lattice} requires only
	$n_1\mid n/d$; here both are $1$. Thus each such subgroup belongs to $\F$.
	
	A nontrivial subgroup with trivial image is $\gen{a^{m_1}}$, where
	$m_1\mid m$ and $m_1<m$. Choose $x_1$ as before, so that the fixed
	subgroup inside $\gen a$ is exactly $\gen{a^{m_1}}$, and take
	$x_2=y=1$. To see that there are no other fixed elements, observe that
	\eqref{eq:fixed} reduces to $(x_1-1)v\equiv-[u]_r\pmod m$. For a given
	$u$ this is solvable precisely when $\gcd(m,x_1-1)=m/m_1$ divides
	$[u]_r$. As $r-1$ is invertible modulo $m/m_1$, this is equivalent to
	$r^u\equiv1\pmod{m/m_1}$. The order of $r$ modulo $m/m_1$ divides $p$
	because $r^p\equiv1\pmod m$. It cannot be $1$, since $m/m_1>1$ and
	$\gcd(m,r-1)=1$. Thus $p\mid u$ and $b^u=1$, proving
	$\Fix(f)=\gen{a^{m_1}}$. Together with Theorem~\ref{th:all}, this gives
	$\F=\mathcal{L}(G)\setminus\{1\}$. Every subgroup strictly between two
	endpoints is nontrivial, so $\F$ is dense.
	
	Finally, suppose $m$ is prime, $n=p^k$, $k\ge2$, and $d=p$.
	By Theorem~\ref{th:lattice}, $\F=[\gen{b^{n/p}},G]$.
	The subgroup $\gen{b^{n/p}}$ is central and is the unique subgroup
	of order $p$ in the cyclic Sylow subgroup $\gen b$. By conjugacy of
	Sylow subgroups, it is the unique subgroup of order $p$ in $G$.
	By Cauchy's theorem, every subgroup whose order is divisible by $p$ contains an element of order $p$ and hence contains this unique subgroup.
	The only other subgroups are $1$ and $\gen a$, since $m$ is prime and
	$\gen a$ is the normal Sylow $m$-subgroup.
	
	Consider a nonempty open interval $(H,K)$. If $\gen a$ lies in it, then $H=1$
	and $p\mid |K|$ because $\gen a<K$. Hence $1<\gen{b^{n/p}}<K$, giving
	a member of $\F$ in the interval. Otherwise every intermediate subgroup
	belongs to $\F$. This proves density.
\end{proof}

We conclude with three illustrative examples, which can also be verified using GAP \cite{9}.

\begin{example}
\begin{enumerate}
\item[(a)] For $G={\rm ZM}(3,2,2)\cong D_6\cong S_3$, we have $d=o_3(2)=2$ and $n=2$ is prime, whereas $n\neq d^2$. In accordance with Corollary 1.4 and Theorem 1.2, $\mathcal{F}=\mathcal{L}(S_3)\setminus\{1\}$ is dense in $\mathcal{L}(S_3)$, but does not form a sublattice of $\mathcal{L}(S_3)$.
\item[(b)] For $G={\rm ZM}(3,4,2)\cong \mathbb{Z}_3\rtimes \mathbb{Z}_4$, we have $m=3$ (prime), $d=o_3(2)=2$, and $n=4=2^2=d^2$. In accordance with Theorems 1.2 and 1.3, $\mathcal{F}=[Z(G), G]=\mathcal{L}(G)\setminus\{1, \langle a\rangle\}$ is simultaneously a sublattice and a dense subset of $\mathcal{L}(G)$ (consisting of $4$ out of the $6$ subgroups of $G$).
\item[(c)] For $G={\rm ZM}(3,8,2)\cong \mathbb{Z}_3\rtimes \mathbb{Z}_8$, we have $m=3$ (prime), $d=o_3(2)=2$, and $n=8=2^3\neq d^2$. In accordance with Theorems 1.2 and 1.3, $\mathcal{F}=\mathcal{L}(G)\setminus\{1, \langle a\rangle\}$ is a dense subset of $\mathcal{L}(G)$, but does not form a sublattice of $\mathcal{L}(G)$ (since $\langle b^4\rangle, \langle a, b^4\rangle \in \mathcal{F}$ are not comparable and their intersection is $1\notin\mathcal{F}$, or equivalently since $\langle b^4\rangle \in \mathcal{F}$ lies strictly below $Z(G)=\langle b^2\rangle$).
\end{enumerate}
\end{example}

\bigskip\noindent{\bf Acknowledgment.} During the preparation of this work, the authors used Google Gemini to verify logical steps of the proofs. They reviewed, tested, and validated the output and take full responsibility for the integrity of the mathematics presented.

\bigskip\noindent{\bf Funding.} The authors did not receive support from any organization for the submitted work. 

\bigskip\noindent{\bf Conflict of interest.} The authors declare that they have no conflict of interest. 

\bigskip\noindent{\bf Data availability.} The manuscript has no associated data.

\vspace*{3ex}
\small

\begin{minipage}[t]{8cm}
Alexandru-Nicolae Obreja\\
Faculty of  Mathematics \\
"Al.I. Cuza'' University \\
Ia\c si, Romania \\
e-mail: {\tt alex.obreja2005@gmail.com}
\end{minipage}
\hfill
\begin{minipage}[t]{5cm}
Marius T\u arn\u auceanu \\
Faculty of  Mathematics \\
"Al.I. Cuza'' University \\
Ia\c si, Romania \\
e-mail: {\tt tarnauc@uaic.ro}
\end{minipage}


\begin{thebibliography}{10}
\bibitem{1} M. Deaconescu and G. Walls, {\it Automotives}, in: C. M. Campbell et al. (Eds.), Groups St Andrews 2009 in Bath: Volume 1, London Mathematical Society Lecture Note Series, Vol. 387, Cambridge University Press, Cambridge, 2011, pp. 228-243.
\bibitem{2} W.C. Calhoun, {\it Counting subgroups of some finite groups}, Amer. Math. Monthly {\bf 94} (1987), 54-59.
\bibitem{3} G. Fasol\u a and M. T\u arn\u auceanu, {\it On groups occurring as absolute centers of finite groups}, Comm. Algebra {\bf 52} (2024), 1826-1831.
\bibitem{4} B. Huppert, {\it Endliche Gruppen}, I, Springer Verlag, Berlin, 1967.
\bibitem{5} A.N. Obreja and M. T\u arn\u auceanu, {\it Extending a property of vector spaces to abelian group}, submitted, arXiv:2611.07224.
\bibitem{6} P. Rowley, {\it Finite groups admitting a fixed-point-free automorphism group}, J. Algebra {\bf 174} (1995), 722-727.
\bibitem{7} M. T\u arn\u auceanu, {\it Counting conjugacy classes and automorphism-conjugacy classes of ZM-groups}, Asian-Eur. J. Math. {\bf 19} (2026), article ID 2550144.
\bibitem{8} J.G. Thompson, {\it Normal $p$-complements for finite groups}, Math. Z. {\bf 72} (1959/1960), 332-354.
\bibitem{9} The GAP Group, \textit{GAP -- Groups, Algorithms, and Programming, Version 4.11.0}, 2020, https://www.gap-system.org.
\end{thebibliography}
\end{document}